\documentclass[12pt]{article}
\usepackage{geometry}
\usepackage{amsmath,amsthm,amscd,amssymb,latexsym, enumerate,bm,lscape,graphicx,nicefrac,hyperref,amsfonts,cite,mathtools,todonotes,mathrsfs,stmaryrd}

\newcommand{\N}{\mathbb{N}}
\newcommand{\Z}{\mathbb{Z}}

\newcommand{\R}{\mathbb{R}}

\newcommand{\E}{\mathbb{E}}

\renewcommand{\P}{\mathbb{P}}
\renewcommand{\cal}{\mathcal}

\renewcommand{\l}{\left}
\renewcommand{\r}{\right}
\newcommand{\mc}{\mathcal}

\newcommand{\lbr}{\llbracket}
\newcommand{\rbr}{\rrbracket}

\newtheorem{info}{}
\newtheorem{theorem}[info]{Theorem}
\newtheorem{corollary}[info]{Corollary}

\newtheorem{lemma}[info]{Lemma}
\newtheorem{proposition}[info]{Proposition}
\newtheorem{remark}[info]{Remark}
\numberwithin{info}{section}

\numberwithin{equation}{section}
\renewcommand{\[}{\begin{equation}}
\renewcommand{\]}{\end{equation}}
\def\la{\lambda}

\title{Notes on the Hybrid Contact-Branching Process
}
\begin{document}

\maketitle

Pax Kivimae \footnote{Department of Mathematics, University of Colorado, Colorado Springs, CO 80933-7150, USA.
E-mail: pkivimae@uccs.edu} and Rinaldo B. Schinazi\footnote{Department of Mathematics, University of Colorado, Colorado Springs, CO 80933-7150, USA.
E-mail: rinaldo.schinazi@uccs.edu}

\begin{abstract}
We introduce a new interacting particle system on $\mathbb{Z}$. Particles give birth on nearest neighbor sites. If the target site is empty the birth rate is $\la_e$. If the target site is already occupied then the birth rate is $\la_i$. Particles die at rate 1. If $\la_i=\la_e$ this is the standard branching random walk for which survival is possible if and only if $\la_i>1/2$. If $\la_i=0$ this is the basic contact process. When $\la_e>0$ and $\la_i>0$ this model can be thought of as a branching random walk in a dynamical random environment. We show that the introduction of a random environment has a major impact on the phase diagram of the branching random walk.
    
\end{abstract}

\section{Introduction}

The hybrid contact-branching process is defined as follows. Particles give birth on nearest neighbor sites on $\Z$. If the target site is empty the birth rate is $\la_e$. If the target site is already occupied then the birth rate is $\la_i$.
Particles die at rate 1. Hence, the dynamics are a hybrid of a contact process and a branching random walk. In particular, if $\la_i=\la_e$ the hybrid process is just a branching random walk with birth rate $\la_i$. On the other hand, if $\la_i=0$ the hybrid process is a basic contact process with birth rate $\la_e$.

There is a long line of research on particle systems and percolation in inhomogeneous or random environments, see Madras et al. \cite{madras1994critical} and the references there for some background on the early research. A lot of the interest in this research centers on the modifications to the phase diagram brought by additional randomness or inhomogeneities in the model, see Aizenman and Grimmett \cite{aizenman1991strict}, Andjel and Rolla \cite{andjel2023enhancements} and Durrett and Schinazi \cite{durrett2000boundary}, for instance. The model introduced in this paper can be thought of as a branching random walk in a random dynamical environment. We show that the introduction of a random environment has a major impact on the phase diagram of a branching random walk.

From a theoretical ecology point of view, the rate $\la_e$ can be thought of as a colonization rate while $\la_i$ can be thought of as the birth rate inside a given community. This model could then be used to formulate hypotheses on the role of colonization on the survival of a population. This is a huge field of study and ours is a very simple (but rather natural) model, see for instance MacArthur and Wilson \cite{macarthur1967island}.

We will now describe some of our results; precise statements will be given in theorems below.
It is easy to see (and well-known) that a standard branching random walk (i.e. our model in the particular case $\lambda_e=\lambda_i$) has a phase transition at $\lambda_i=1/2$. The standard branching random walk dies out if and only if $\lambda_i\leq 1/2$.  

$\bullet$ If $\lambda_i<1/2$ we show that it is not enough to have $\lambda_e$ barely above 1/2 to make our hybrid process survive. In fact, the hybrid process dies out for all $\lambda_e<1/(1+2\lambda_i)$. As a side result, this gives a new proof of the lower bound $\lambda_c\geq 1$ where $\lambda_c$ is the critical value of the basic contact process.  

$\bullet$ In the case $\lambda_i=1/2$ the dying branching random walk can be brought back to life in the hybrid process if $\lambda_e\ge 0.97$. 

$\bullet$ If $\lambda_i>1/2$ survival of the hybrid process is possible for all $\lambda_e>0$, so even a microscopic (but positive) $\lambda_e$ is enough for the particles to survive and grow exponentially on any finite interval with positive probability. 

\begin{figure}[h]
    \centering
    \includegraphics[width=0.75\linewidth]{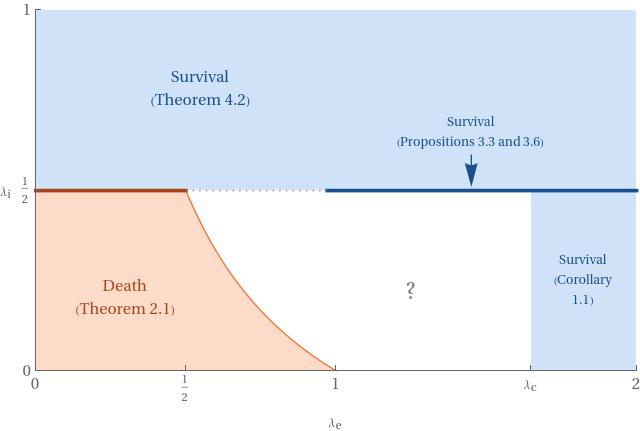}
    \caption{The survival/death phase diagram that follows from our methods.}
    \label{fig:phase diagram}
\end{figure}

\subsection{Notation}

Let $\N=\{1,2,3,\cdots\}$ and $\N_0=\N\cup \{0\}=\{0,1,2,\cdots\}$.

We denote the configuration of the hybrid process at time $t$ by $\zeta_t$. For $x\in\Z$, $\zeta_t(x)$ denotes the number of particles at site $x$ at time $t$.

For a configuration $\zeta$, let $\zeta^{x-}$ denote the configuration that is the same as $\zeta$ everywhere except possibly at $x$, where $\zeta^{x-}(x)=(\zeta(x)-1)_+$. Similarly, let $\zeta^{x+}$ denote the configuration where we modify $\zeta^{x+}(x)=\zeta(x)+1$. For a function $\zeta:\Z\to \N_0$, we will denote its total number of particles as $|\zeta|=\sum_{x\in \Z}\zeta(x)$ (which may be infinite). We will denote the set of finite configurations as 
\[\mc{E}_{fin}=\{\zeta:\Z\to \N_0:|\zeta|<\infty\}.\]

Unless otherwise stated, we start from a non-zero initial configuration $\zeta_0\in\mathcal{E}_{fin}$.

\subsection{The Graphical Construction}
\label{subsec:graphical}

To set the notation, we recall the standard graphical construction.
All the Poisson processes we will use below are independent. For each $x\in \Z$, let $(N_n(x))_{n\geq 1}$ be a sequence of rate 1 Poisson processes. At an occurrence time of $N_n(x)$ we replace $\zeta_t(x)$ by $\zeta_t(x)-1$ if $\zeta_t(x)\geq n$. For each ordered pair $(x,y)$ of nearest neighbors in $\Z$ let $(N_n^i(x,y))_{n\geq 1}$ be a sequence of rate $\la_i$ Poisson processes and let $(N_n^e(x,y))_{n\geq 1}$ be a sequence of rate $\la_e$ Poisson processes. At an occurrence time of $N_n^i(x,y)$ we replace $\zeta_t(y)$ by $\zeta_t(y)+1$ if $\zeta_t(x)\geq n$ and $\zeta_t(y)\geq 1$. At an occurrence of $N_n^e(x,y)$ we replace $\zeta_t(y)$ by $\zeta_t(y)+1$ if $\zeta_t(x)\geq n$ and $\zeta_t(y)=0$. It is easy to check this construction yields the prescribed rates for the hybrid process. We call the occurrences of $N_n(x)$ death marks, the occurrences of $N^i_n(x,y)$ interior birth arrows and the occurrences of $N^e_n(x,y)$ exterior birth arrows, each with source $(x,n)$ and target $y$.

Note that as written, the Poisson processes $N_n^i(x,y)$ and $N_n^e(x,y)$ for different values of $(\lambda_i,\lambda_e)$ are not coupled. To compare different parameters we instead obtain them by thinning Poisson processes of a larger fixed rate, so that increasing $\lambda_i$ or $\lambda_e$ only adds arrows. Under this graphical coupling $\zeta^{\zeta_0,\lambda_i,\lambda_e}_t$ is monotonic in $(\zeta_0,\lambda_i,\lambda_e)$. In particular, the process is attractive. To see this, note that each death mark and each birth arrow acts on configurations through a map which is non-decreasing for the coordinatewise order. This is clear for death marks and interior birth arrows. For an exterior birth arrow with source $(x,n)$ and target $y$, let $\zeta\le \zeta'$. If the arrow acts on $\zeta$ but not on $\zeta'$, then either $\zeta'(y)\ge 1$, in which case the new value of $\zeta(y)$ is $1\le \zeta'(y)$, or $\zeta'(x)<n$, which is impossible as $\zeta(x)\ge n$. If it acts on $\zeta'$ but not on $\zeta$, the order is trivially preserved. Since moreover each birth map $g$ satisfies $g(\zeta)\ge \zeta$, the same induction over the (locally finitely many) events shows that removing birth arrows from the graphical construction can only decrease the process. This is the form in which monotonicity in $(\lambda_i,\lambda_e)$ and the restricted processes of Section \ref{sec:lambda_i>1/2} are compared to $\zeta_t$.

Monotonicity immediately gives the trivial part of the phase diagram.

\begin{corollary}
\label{cor: trivial part of the phase diagram}
If $\max(\lambda_i,\lambda_e)\le 1/2$, the process dies out almost surely. If $\lambda_e>\lambda_c$, the process survives with positive probability for every $\lambda_i\ge 0$.
\end{corollary}
\begin{proof}
By monotonicity, the process is dominated by the branching random walk with birth rate $\max(\lambda_i,\lambda_e)\le 1/2$. The number of particles of this branching random walk is a critical or subcritical branching process, so it dies out almost surely, see for instance \cite{schinazi2014classical}. In the other direction, the process dominates the basic contact process with birth rate $\lambda_e$ (the case $\lambda_i=0$), which survives with positive probability when $\lambda_e>\lambda_c$, see \cite{liggett1985interacting}.
\end{proof}

\begin{remark}
\label{rem:not additive}
Unlike the contact process and the branching random walk, the hybrid process is not additive: two particles together can do more than the same two particles started separately. For example, take $\lambda_e=0<\lambda_i$. A single particle at $0$ has two empty neighbors, so it never gives birth, and the process started from $\delta_0$ has at most one particle at all times; the same holds from $\delta_1$. Started from $\delta_0+\delta_1$, however, each particle gives birth onto the other's site at rate $\lambda_i$, so with positive probability there are three particles at time $1$. Hence $\zeta^{\delta_0+\delta_1}_t$ is not dominated by $\zeta^{\delta_0}_t+\zeta^{\delta_1}_t$, under any coupling.
\end{remark}

\section{Results in the case \texorpdfstring{$\lambda_i<1/2$}{lambda\_i<1/2}}

The goal of this section is to prove the following result, which shows that the process dies in a non-trivial region of $\lambda_i<1/2$.

\begin{theorem}
\label{theorem: results for lambda_i<1/2 and lambda_e small}
Fix $0\leq \lambda_i<1/2\le \lambda_e$ satisfying $\lambda_e(1+2\lambda_i)<1$. Then the survival probability is zero. Moreover, there is some $c=c(\lambda_i,\lambda_e)>0$ such that for any $t\ge 0$ and initial condition $\zeta_0\in \mc{E}_{fin}$, we have that
\[\P(\zeta_t \text{ is alive})\le |\zeta_0|\exp(-ct).\]
\end{theorem}

Note that by taking $\lambda_i=0$ in Theorem \ref{theorem: results for lambda_i<1/2 and lambda_e small} we get a new proof that the basic contact process dies out for $\lambda_e<1$, a well-known  result, see Section 2 in Chapter VI in Liggett (1985) \cite{liggett1985interacting}. That proof is built on several non-trivial properties of the basic contact process. In contrast our proof comes from a direct analysis of the hybrid process generator.

More generally, for $\lambda_i\ge 0$ let $\lambda_e^c(\lambda_i)$ be the infimum of the $\lambda_e$ for which the hybrid process started from $\delta_0$ survives with positive probability. By monotonicity in $\lambda_e$ the process survives with positive probability for every $\lambda_e>\lambda_e^c(\lambda_i)$. Theorem \ref{theorem: results for lambda_i<1/2 and lambda_e small}, Corollary \ref{cor: trivial part of the phase diagram} and monotonicity in $\lambda_i$ then give, for $\lambda_i<1/2$,
$$\frac{1}{1+2\lambda_i}\leq \lambda_e^c(\lambda_i)\leq \lambda_e^c(0).$$

The idea for the proof of Theorem \ref{theorem: results for lambda_i<1/2 and lambda_e small} will be to find a suitable Lyapunov function for the process. In particular, we find a function $F:\mc{E}_{fin}\to [0,\infty)$, such that $F(0)=0$ and $F(\zeta)\ge 1$ whenever $|\zeta|>0$, for which $F(\zeta_0)\le |\zeta_0|$. Then if we show $\E[F(\zeta_t)]\le F(\zeta_0)e^{-ct}$, Markov's inequality would complete the proof. The key to showing this is to prove that $\cal{L}F(\zeta)\le -cF(\zeta)$, for all $\zeta\in \mc{E}_{fin}$, where $\cal{L}$ is the infinitesimal generator of the process $\zeta_t$.

To continue we must recall the infinitesimal generator of the process. For this, it is convenient to introduce the function $\lambda:\N_0\to \R$, which is given by $\lambda(0)=\lambda_e$ and $\lambda(x)=\lambda_i$ for $x\in \N$.

\begin{lemma}
\label{lem:generator:basic formula for the generator}
Let $f:\mc{E}_{fin}\to \R$ be such that there is $C>0$ with $|f(\zeta^{x\pm })-f(\zeta)|\le C$ for any $\zeta \in \mc{E}_{fin}$ and $x\in \Z$. For $\zeta\in \mc{E}_{fin}$ define
\[
\mc{L}(f)(\zeta)=\sum_{x\in \Z}\zeta(x)\l(\l(f(\zeta^{x-})-f(\zeta)\r)+\sum_{y=x\pm 1}\lambda(\zeta(y))\l(f(\zeta^{y+})-f(\zeta)\r)\r). \label{eqn: inf generator formula}
\]
Then for any initial configuration $\zeta_0\in \mc{E}_{fin}$, the process
\[M_t^f=f(\zeta_t)-f(\zeta_0)-\int_0^t \mc{L}f(\zeta_s)ds\]
is a martingale with respect to the natural filtration of $\zeta_t$. In particular, for $t\ge 0$ we have that
\[\E[f(\zeta_t)]=f(\zeta_0)+\int_0^t \E[\mc{L}f(\zeta_s)]ds.\]
\end{lemma}
This follows from Dynkin's formula, see for instance \cite{liggett2010continuous}. Recall that for the branching random walk with $\lambda_i<1/2$ a suitable Lyapunov function is $T(\zeta):=|\zeta|$. To modify this function to our case, notice that the generator in the branching random walk case is almost the same as (\ref{eqn: inf generator formula}) except with $\lambda(0)=\lambda_i$ instead of $\lambda(0)=\lambda_e$. In particular, the only difference between the generator in this and our case is the contribution for $x\in \Z$ with $\zeta(x)\ge 1$ and $\zeta(y)=0$ for at least one $y=x\pm 1$. 

The simplest class of functions that we can add to $T$ to counteract this difference is a two point function of the form $\sum_{x\in \Z}c(\zeta(x),\zeta(x+1))$.  The function $P$ we choose counts the number of adjacent pairs $(x,x+1)$ where both $x$ and $x+1$ are occupied. More formally, let $o_x(\zeta)=I_{\zeta(x)>0}$, then $P(\zeta)=\sum_{x\in \Z}o_{x}(\zeta)o_{x+1}(\zeta)$. 

More specifically, the functions we will consider are of the form $T-uP$. We first show an inequality which shows that for $u\le 1$, the function $T(\zeta)-uP(\zeta)\ge 0$ with equality if and only if $|\zeta|=0$.

\begin{lemma}
\label{lem:generator:T-P >0}
For any $\zeta\in \mc{E}_{fin}$,
\[T(\zeta)-P(\zeta)\ge I_{|\zeta|>0}.\]
\end{lemma}
\begin{proof}
The statement is clear if $|\zeta|=0$ so assume that $|\zeta|>0$. Then for $(x,x+1)$ to be an occupied pair in $\zeta$, we need that $\zeta(x)>0$ and $\zeta(x+1)>0$. In particular, $x$ cannot be the rightmost point in the support of $\zeta$. Thus
\[P(\zeta)=\#\{x:\zeta(x)>0 \text{ and }\zeta(x+1)>0\}\le \#\{x:\zeta(x)>0\}-1\le \sum_{x\in \Z}\zeta(x)-1=T(\zeta)-1.\]
\end{proof}

Now the remainder of our preliminary work is simply to bound $\mc{L}(T-uP)(\zeta)$. The first step in this is to compute $\mc{L}(T)$ and $\mc{L}(P)$. For this let $m_x=o_{x-1}+o_{x+1}$ denote the number of occupied neighboring sites, so that $2-m_x$ is the number of unoccupied neighboring sites. Then we have the following.

\begin{lemma}
\label{lem:generator:lyaponuv bound}
For any $\zeta\in\mc{E}_{fin}$ we have that
\[
\mc{L}(T)(\zeta)=\sum_{x\in \Z}\l(
\begin{cases}
\zeta(x)(-1+\lambda_e(2-m_x(\zeta))+\lambda_im_x(\zeta));\; & \zeta(x)\ge 2\\
-1+\lambda_e(2-m_x(\zeta))+\lambda_im_x(\zeta); \; & \zeta(x)=1\\
0; \; & \zeta(x)=0\\
\end{cases}
\r),
\]
\[
\mc{L}(P)(\zeta)=\sum_{x\in \Z}\l(
\begin{cases}
\zeta(x)\lambda_e\sum_{y=x\pm 1}(1-o_y(\zeta))m_y(\zeta);\; &\zeta(x)\ge 2\\
-m_x(\zeta)+\lambda_e\sum_{y=x\pm 1}(1-o_y(\zeta))m_y(\zeta);\; &\zeta(x)=1\\
0;\; &\zeta(x)=0\\
\end{cases}
\r).
\]
\end{lemma}
\begin{proof}
It is routine to see that
\[\mc{L}(T)(\zeta)=\sum_{x\in \Z}\zeta(x)\l(-1+\sum_{y=x\pm 1}\lambda(\zeta(y))\r).\]
The claimed expression for $\mc{L}(T)(\zeta)$ then follows by expanding this into cases, and noticing that 
\[\sum_{y=x\pm 1}\lambda(\zeta(y))=\lambda_e(2-m_x(\zeta))+\lambda_im_x(\zeta).\]
Next, for $\mc{L}(P)(\zeta)$, note that $P(\zeta^{x-})-P(\zeta)=-I_{\zeta(x)=1}m_x$, as if a site becomes unoccupied, it breaks pairs with both its neighbors. In addition, note that 
\[P(\zeta^{y+})-P(\zeta)=I_{\zeta(y)=0}(I_{\zeta(y-1)>0}+I_{\zeta(y+1)>0})=I_{\zeta(y)=0}m_y(\zeta)=(1-o_y(\zeta))m_y(\zeta).\]
As $\lambda(\zeta(y))(1-o_y(\zeta))=\lambda_e(1-o_y(\zeta))$, this easily yields the claimed expression for $\mc{L}(P)(\zeta)$.
\end{proof}

Now we give our bound on $\cal{L}(T-u P)(\zeta)$, which holds for $u$ in a very specific range. The existence of such a $u$ is the only place where we use the inequality $\lambda_e(1+2\lambda_i)<1$.

\begin{lemma}
\label{lem:generator:lyaponuv bound -2}
Assume for $\lambda_i<1/2\le \lambda_e$ that $\lambda_e(1+2\lambda_i)<1$. Then the interval $\l(\frac{2\lambda_e-1}{2\lambda_e},\frac{1-2\lambda_i}{2}\r)$ is non-empty, and for any $u\in \allowbreak\l(\frac{2\lambda_e-1}{2\lambda_e},\frac{1-2\lambda_i}{2}\r)$ there is $\gamma>0$ such that
\[\cal{L}(T-u P)(\zeta)\le -\gamma|\zeta|.\]
\end{lemma}
\begin{proof}
The fact that $\l(\frac{2\lambda_e-1}{2\lambda_e},\frac{1-2\lambda_i}{2}\r)$ is non-empty if $\lambda_e(1+2\lambda_i)<1$ is routine. As a reminder, we first note that when $\zeta(x)\ge 1$ we have that $m_{x\pm 1}\ge 1$, as $x$ is an occupied neighbor. Thus if $\zeta(x)\ge 1$ we have that 
\[\sum_{y=x\pm 1}(1-o_y(\zeta))m_y(\zeta)\ge \sum_{y=x\pm 1}(1-o_y(\zeta))=2-m_x(\zeta).\]
From this bound we see that
\[
\mc{L}(P)(\zeta)\ge \sum_{x\in \Z}\l(
\begin{cases}
\zeta(x)\lambda_e(2-m_x(\zeta));\; &\zeta(x)\ge 2\\
-m_x(\zeta)+\lambda_e(2-m_x(\zeta));\; &\zeta(x)=1\\
0;\; &\zeta(x)=0\\
\end{cases}
\r).
\]
In particular
\[\cal{L}(T-u P)(\zeta)\le \sum_{x\in \Z}\l(
\begin{cases}
\zeta(x)\left(-1+\lambda_im_x(\zeta)+\lambda_e(2-m_x(\zeta))(1-u)\right);\; &\zeta(x)\ge 2\\
-1+(\lambda_i+u)m_x(\zeta)+\lambda_e(2-m_x(\zeta))(1-u);\; &\zeta(x)=1\\
0;\; &\zeta(x)=0\\
\end{cases}
\r).\]
In particular, we have that
\[\cal{L}(T-u P)(\zeta)\le -\gamma \sum_{x\in \Z}\zeta(x)=-\gamma|\zeta|,\]
where 
\[\gamma:=-\max_{m=0,1,2}\l(\left(-1+\lambda_im+\lambda_e(2-m)(1-u)\right), \l(-1+(\lambda_i+u)m+\lambda_e(2-m)(1-u)\r)\r).\]
What is left to show is that $\gamma>0$. To compute $\gamma$, note that as both expressions are linear in $m$, it suffices to consider $m\in \{0,2\}$. The $m=0$ terms coincide, and so we are left with
\[-\gamma=\left(-1+2\lambda_i\right)\vee \l(-1+2(\lambda_i+u)\r)\vee \left(-1+2\lambda_e(1-u)\right).\]
One may easily show then that the inequality $\gamma>0$ is equivalent to our assumption that $u\in  (1-\frac{1}{2\lambda_e},\frac{1}{2}-\lambda_i)=(\frac{2\lambda_e-1}{2\lambda_e},\frac{1-2\lambda_i}{2})$.
\end{proof}

We are now prepared to complete the proof of Theorem \ref{theorem: results for lambda_i<1/2 and lambda_e small}.

\begin{proof}[Proof of Theorem \ref{theorem: results for lambda_i<1/2 and lambda_e small}.]
We take $F=T-uP$ for any $u\in \l(\frac{2\lambda_e-1}{2\lambda_e},\frac{1-2\lambda_i}{2}\r)$. By Lemma \ref{lem:generator:lyaponuv bound -2}, $P\ge 0$ and $u\ge 0$, there is $\gamma>0$ such that
\[\mathcal{L}(F)(\zeta)\le -\gamma F(\zeta) \;\text{ for all }\;\zeta\in \mathcal{E}_{fin}.\]
By Lemma \ref{lem:generator:basic formula for the generator}, we have that 
\[\E[F(\zeta_t)]=F(\zeta_0)+\int_0^t \E[\mc{L}F(\zeta_s)]ds\le F(\zeta_0)-\gamma\int_0^t \E[F(\zeta_s)]ds.\]
By Dynkin's formula, $m(t):=\E[F(\zeta_t)]$ is locally absolutely continuous and satisfies $m'(t)\le -\gamma m(t)$ for almost every $t$. Gr\"{o}nwall's inequality shows that 
\[\E[F(\zeta_t)]\le F(\zeta_0)\exp(-\gamma t).\]
Observing that $F(\zeta)\le T(\zeta)=|\zeta|$, and that $F\ge T-P\ge I_{|\zeta|>0}$ by Lemma \ref{lem:generator:T-P >0} as $0\le u<1/2$, we see by Markov's inequality that
\[\P(\zeta_t \text{ is alive})\le \E[F(\zeta_t)]\le F(\zeta_0)\exp(-\gamma t)\le |\zeta_0|\exp(-\gamma t),\]
which completes the proof.
\end{proof}

\section{Results in the case \texorpdfstring{$\lambda_i=1/2$}{lambda\_i=1/2}}

In this section we fix $\lambda_i=1/2$, so that the branching random walk dies out. We show that the hybrid process survives for $\lambda_e>1$ (Proposition \ref{prop:lambda=1/2:surivial for lambda_e>1}) and for $\lambda_e\in [0.97,1]$ (Proposition \ref{proposition: results for lambda_i=1/2: survival for lambda_e<1}). The key observation is that the left-most and right-most occupied sites always have an empty neighbor, which gives the total number of particles an upward drift compared to the branching random walk. In both cases, survival follows from finding a suitable superharmonic function and applying the optional stopping theorem. The case $\lambda_e>1$ should be thought of as a warm-up, as its proof is much simpler but already contains the key ideas used in the case $\lambda_e\in [0.97,1]$.

For $n\ge 1$, we define two subsets of the set $\mc{E}_{fin}\setminus \{0\}$ (i.e. the set of non-zero configurations). First $\mc{E}_{n}=\{\zeta\in \mc{E}_{fin}\setminus \{0\}:|\zeta|=n\}$ and $\mc{E}_{\ge n}=\{\zeta\in \mc{E}_{fin}\setminus \{0\}:|\zeta|\ge  n\}$. We note that we have intentionally defined these subsets so that $\zeta\in \mc{E}_{n}$ implies that $|\zeta|=n$ and that $\zeta\neq 0$. 

For $\zeta\in \mc{E}_{fin}$, we also define $|\zeta|_{\partial}=\sum_{x\in \Z}\zeta(x)\sum_{y=x \pm 1}I_{\zeta(y)=0}$. This number is such that the total birth rate at empty sites is $\lambda_e|\zeta|_{\partial}$. We note that as every particle can border at most two empty sites, we have that $|\zeta|_{\partial}\le 2|\zeta|$.

We begin with the following computation:

\begin{lemma}
\label{lem: lambda_i=1/2: generator on functions of the total}
Fix any $\lambda_i,\lambda_e\in (0,\infty)$. For any $f:\N_0\to \R$ and $\zeta\in \mc{E}_{n}$ we have that 
\[\mc{L}(f\circ T)(\zeta)=n(f(n-1)-f(n))+(2\lambda_in+\lambda_b|\zeta|_{\partial})(f(n+1)-f(n))\]
where $\lambda_b:=\lambda_e-\lambda_i$. In addition, $\mc{L}(f\circ T)(0)=0$.
\end{lemma}
\begin{proof}
By Lemma \ref{lem:generator:basic formula for the generator}, we have that
\[\mc{L}(f\circ T)(\zeta)=\sum_{x\in \Z}\zeta(x)\l(f(n-1)-f(n)+\sum_{y=x\pm 1}\lambda(\zeta(y))\l(f(n+1)-f(n)\r)\r)
\label{eqn:lambda_i=1/2:ignore-3482734}
\]
where we have made the replacement $(f\circ T)(\zeta^{x-})=f(n-1)$ (which holds when $\zeta(x)>0$, which is required for the term to be non-zero) and $(f\circ T)(\zeta^{y+})=f(n+1)$, which holds always. Now as $\sum_{x\in \Z}\zeta(x)=|\zeta|=n$, we may further simplify (\ref{eqn:lambda_i=1/2:ignore-3482734}) to
\begin{align}
    &\l(\sum_{x\in \Z}\zeta(x)\r)\l(f(n-1)-f(n)\r)+\l(\sum_{x\in \Z}\sum_{y=x\pm 1}\zeta(x)\lambda(\zeta(y))\r)\l(f(n+1)-f(n)\r)\\
    &=n\l(f(n-1)-f(n)\r)+\sum_{x\in \Z}\zeta(x)\l(\lambda_i\sum_{y=x\pm 1}I_{\zeta(y)>0}+\lambda_e\sum_{y=x\pm 1}I_{\zeta(y)=0}\r)\l(f(n+1)-f(n)\r)\\
    &=n\l(f(n-1)-f(n)\r)+\sum_{x\in \Z}\zeta(x)\l(\lambda_i2+(\lambda_e-\lambda_i)\sum_{y=x\pm 1}I_{\zeta(y)=0}\r)\l(f(n+1)-f(n)\r)\\
    &= n\l(f(n-1)-f(n)\r)+(2\lambda_i n+(\lambda_e-\lambda_i)|\zeta|_{\partial})\l(f(n+1)-f(n)\r).
\end{align}
\end{proof}

\subsection{The case \texorpdfstring{$\lambda_e>1$}{lambda\_e>1}}

Assume that $\lambda_i=1/2$ and $\lambda_e>1/2$ for the remainder of this section, including Section \ref{subsec:lambda_e<=1}; the restriction $\lambda_e>1$ is only used in (\ref{eqn: lambda_i=1/2: mcL is superharmonic}) and Proposition \ref{prop:lambda=1/2:surivial for lambda_e>1}. In addition, we will use the notation $\lambda_b=\lambda_e-\lambda_i=\lambda_e-1/2>0$ and $\kappa=2\lambda_b-1=2(\lambda_e-1)$.

Lemma \ref{lem: lambda_i=1/2: generator on functions of the total} in this case reads that for $\zeta \in \mc{E}_n$
\[\mc{L}(f\circ T)(\zeta)=n(f(n-1)-f(n))+(n+\lambda_b |\zeta|_{\partial})(f(n+1)-f(n)),\label{eqn: lambda_i=1/2: mcL}\]
This generator is not easy to work with due to the dependence on $|\zeta|_{\partial}$. However, we can obtain some bounds on this operator by noticing that for $\zeta\in \mc{E}_{\ge 1}$, we have that $|\zeta|_{\partial}\ge 2$. Indeed this follows by noting that the left-most occupied site must have an empty neighbor to the left, and similarly for the right-most occupied site. Making the replacement $|\zeta|_{\partial}\mapsto 2$ in (\ref{eqn: lambda_i=1/2: mcL}) gives a second-order difference operator, $L_{\kappa}$, that only depends on $n$. Specifically, for $n\in \N$, 
\[L_{\kappa}f(n)=n(f(n-1)-f(n))+(n+\kappa+1)(f(n+1)-f(n)),\label{eqn: lambda_i=1/2:Lk definition}\]
and in addition $L_{\kappa}f(0)=0$ on the boundary. Comparing this to (\ref{eqn: lambda_i=1/2: mcL}), we find that
\[\mc{L}(f\circ T)(\zeta)=L_{\kappa}(f)(n)+\lambda_b(|\zeta|_{\partial}-2)(f(n+1)-f(n)).\label{eqn: lambda_i=1/2: gap of mcL to L}\]
If the function $f$ is non-increasing then $f(n+1)-f(n)\le 0$ for every $n$, and so using our lower bound $|\zeta|_{\partial}\ge 2$, we see that the second term on the right side of (\ref{eqn: lambda_i=1/2: gap of mcL to L}) is non-positive. Thus, for $\zeta\in \mc{E}_n$,
\[\mc{L}(f\circ T)(\zeta)\le L_{\kappa}f(n).\label{eqn:lambda_i=1/2:simple comparison to three-term}\]

The utility of (\ref{eqn:lambda_i=1/2:simple comparison to three-term}) is that $L_{\kappa}$ is much easier to work with. In particular, it is elementary to find solutions to the equation $L_{\kappa}f=0$, as it may be converted into a simple three-term recurrence, which is easily solved iteratively. In particular, we have the following elementary lemma which we give without proof.

\begin{lemma}
\label{lem:lambda_i=1/2:3-term solution}
Fix $\alpha>-1$. We define the function $u_\alpha:\N_0 \to \R$ with $u_\alpha(0)=1$ and for $n\in \N$,
\[u_{\alpha}(n)=\prod_{k=1}^{n}\frac{k}{k+\alpha} \]
This function is harmonic with respect to $L_{\alpha}$ in the sense that $L_{\alpha}u_{\alpha}(n)=0$ for $n\ge 1$. Moreover, if $\alpha>0$, the function $u_{\alpha}$ is non-increasing, positive, and has $\lim_{n\to \infty}u_{\alpha}(n)=0$.
\end{lemma}

If we assume that $\lambda_e>1$ (so that $\kappa>0$), Lemma \ref{lem:lambda_i=1/2:3-term solution} and equation (\ref{eqn:lambda_i=1/2:simple comparison to three-term}) imply that $u_{\kappa}$ is superharmonic with respect to $\cal{L}$, in the sense that
\[\mc{L}(u_{\kappa}\circ T)(\zeta)\le 0 \text{ for any }\zeta\in\mc{E}_{fin}.\label{eqn: lambda_i=1/2: mcL is superharmonic}\]

In particular, since $\mc{L}$ is the infinitesimal generator of the process, Lemma \ref{lem:generator:basic formula for the generator} implies that $u_{\kappa}(|\zeta_t|)$ is a supermartingale if $\lambda_e>1$. From this, survival for $\lambda_e>1$ will follow from standard martingale theory.
\begin{proposition}
\label{prop:lambda=1/2:surivial for lambda_e>1}
If $\lambda_i=1/2$ and $\lambda_e>1$, the survival probability is positive.
\end{proposition}
\begin{proof}
Fix a non-zero initial configuration $\zeta_0\in \mc{E}_{fin}$. We define the stopping time $\tau=\inf \{t\in (0,\infty):|\zeta_t|=0\}$. To demonstrate a non-zero chance of survival we need to show that $\P(\tau=\infty)>0$.

The above work establishes that $X_t=u_{\kappa}(|\zeta_t|)$ is a supermartingale. As $0\le X_t\le 1$ the optional stopping theorem implies that
\[\E[X_{t\wedge \tau}]\le X_0= u_{\kappa}(|\zeta_0|)<1, \label{eqn:lambda_i=1/2:ignore-343897428}\]
for any $t\ge 0$. However, $\E[X_{t\wedge \tau}]\ge \E[X_\tau I_{\tau\le t}]=\P(\tau\le t)$, so taking the limit $t\to \infty$ we find that
\[\P(\tau<\infty)=\lim_{t\to \infty}\P(\tau\le t)<1,\]
which completes the proof as then $\P(\tau=\infty)=1-\P(\tau<\infty)>0$.
\end{proof}

We now give a comparison to the process that just has one extra birth on the left- and right-most points.  As $\lambda_e\ge \lambda_i$, we may define $\zeta_t$ using an alternative version of the graphical construction. Here we have a collection of standard arrows which occur at a rate $\lambda_i$. These will always cause a birth. We also have a collection of extra birth arrows which occur with rate $\lambda_e-\lambda_i$. These only cause a birth if the target is empty. Death marks also occur at rate $1$ and function as in the standard construction.

We define a new process $\tilde{\zeta}_t$ using the standard arrows and death marks in the same way. However, an extra birth arrow will now only cause a birth if it has index $1$ and the target $(x,t)$ has either $\tilde{\zeta}_t(y)=0$ for all $y\le x$ or $\tilde{\zeta}_t(y)=0$ for all $y\ge x$. Roughly, this corresponds to only allowing  the leftmost and rightmost particles to respond to extra birth arrows. If $\tilde{\zeta}_0=\zeta_0$, it is easily checked that $\tilde{\zeta}_t\le \zeta_t$ for all $t\ge 0$. Now we observe that $|\tilde{\zeta}_t|$ is a birth-death process with
\[0 \to 1 \text{ with rate }0\]
and for $n\ge 1$,
\[n \to n+1 \text{ with rate } n+2(\lambda_e-\lambda_i) \]
and
\[n \to n-1 \text{ with rate } n.\] That is, its generator is $L_{\kappa}$, and $\tilde{\zeta}_t$ is the process for which the replacement $|\zeta|_{\partial}\mapsto 2$ above is exact.

\begin{lemma}
\label{lem:lambda_i=1/2:toy model}
The process $\tilde{\zeta}_t$ survives with positive probability if and only if $\lambda_e>1$.
\end{lemma}
\begin{proof}
This process is transient if and only if the process $\tilde{\zeta}_t$ has a positive chance of survival. Using the criterion for a birth-death process to be transient \cite{Conditions-for-transience}, we see that $\tilde{\zeta}_t$ is transient if and only if
\[\sum_{i=1}^{\infty}\prod_{n=1}^i\frac{n}{n+2(\lambda_e-\lambda_i)}<\infty.\label{eqn:lambda_i=1/2:toy sum}\]
Let $a:=2(\lambda_e-\lambda_i)$. If $a\le 1$, then each term is at least $\prod_{n=1}^i\frac{n}{n+1}=\frac{1}{i+1}$, so the sum is infinite. If $a>1$, we recall that $\log(1+x)\ge x-x^2$ for $x>0$ so that
\begin{align}
\prod_{n=1}^i\frac{n}{n+a}&=\prod_{n=1}^i\frac{1}{1+a/n}\le \exp \left(-\sum_{n=1}^{i}\log(1+a/n)\right)\le \exp \left(-\sum_{n=1}^{i}\left(\frac{a}{n}-\left(\frac{a}{n}\right)^2\right)\right)\nonumber\\
&\le \exp \left(-\sum_{n=1}^{i}\frac{a}{n} +\sum_{n=1}^{\infty}\left(\frac{a}{n}\right)^2\right)\le \exp \left(-a \left(\int_1^i\frac{dx}{x}\right) +\sum_{n=1}^{\infty}\left(\frac{a}{n}\right)^2\right)\nonumber\\
&
=\frac{1}{i^a}\exp \left(\sum_{n=1}^{\infty}\left(\frac{a}{n}\right)^2\right),\nonumber
\end{align}
 and as $a>1$, this shows that (\ref{eqn:lambda_i=1/2:toy sum}) holds.
\end{proof}

\begin{remark}
\label{rem:lambda_i=1/2:toy model}
As $\tilde{\zeta}_t\le\zeta_t$, Lemma \ref{lem:lambda_i=1/2:toy model} gives a second proof of Proposition \ref{prop:lambda=1/2:surivial for lambda_e>1}. As $\tilde{\zeta}_t$ dies out for $\lambda_e\le 1$, the bound $|\zeta|_{\partial}\ge 2$ alone cannot give survival for $\lambda_e\le 1$, which is why Section \ref{subsec:lambda_e<=1} also uses the configurations with $|\zeta|_{\partial}\ge 3$.
\end{remark}

\subsection{The case \texorpdfstring{$\lambda_e\le 1$}{lambda\_e<=1}}
\label{subsec:lambda_e<=1}

Our next task will be to extend the proof of Proposition \ref{prop:lambda=1/2:surivial for lambda_e>1} to a small region of $\lambda_e\le 1$. Specifically, we show the following.

\begin{proposition}
\label{proposition: results for lambda_i=1/2: survival for lambda_e<1}
If $\lambda_i=1/2$ and $\lambda_e\in [0.97,1]$, the process survives with non-zero probability.
\end{proposition}

We will assume that $\lambda_e\in (1/2,1]$ for the remainder of the section, so that $\kappa=2(\lambda_e-1)\le 0$.

The first obstruction to modifying the above proof is the fact that when $\kappa <0$ the function $u_{\kappa}$ now becomes strictly increasing. To fix this, we take some $\epsilon\in (|\kappa|,\lambda_b)$ and instead work with the function $v_{\epsilon}:=u_{\kappa+\epsilon}$, which is now non-increasing. However, we must now work with $L_{\kappa+\epsilon}$, for which the analogue of (\ref{eqn: lambda_i=1/2: gap of mcL to L}) is for $\zeta\in \mc{E}_{n}$ that
\[\mc{L}(f\circ T)(\zeta)=L_{\kappa+\epsilon}(f)(n)+(\lambda_b (|\zeta|_{\partial}-2)-\epsilon)(f(n+1)-f(n)).\]
As $v_{\epsilon}$ is non-increasing and $L_{\kappa+\epsilon}v_{\epsilon}=0$, we see that
\[\mc{L}(v_\epsilon\circ T)(\zeta)=-(\lambda_b (|\zeta|_{\partial}-2)-\epsilon)\Delta_\epsilon(n),\label{eqn: lambda_i=1/2:mcLv}\]
where $\Delta_\epsilon(n):=v_{\epsilon}(n)-v_{\epsilon}(n+1)>0$.

The next obstruction is that we don't have that $\mc{L}(v_\epsilon\circ T)(\zeta)\le 0$ in general. Indeed if $|\zeta|_{\partial}=2$, we have that $\mc{L}(v_{\epsilon}\circ T)(\zeta)=\epsilon\Delta_\epsilon(n)>0$. We will add an additional function to $v_\epsilon\circ T$. To motivate this function, observe that $|\zeta|_{\partial}=2$ is essentially the worst case of our bound $|\zeta|_{\partial}\ge 2$. Instead, when $|\zeta|_{\partial}\ge 3$, we have that $\mc{L}(v_\epsilon\circ T)(\zeta)\le (\epsilon-\lambda_b)\Delta_\epsilon(n)$ which is negative as we have assumed that $\epsilon<\lambda_b$. To set up notation, we introduce the set of bad configurations
\[\mc{B}=\{\zeta\in\mc{E}_{fin}:|\zeta|_{\partial}\le 2\},\]
and refer to the complement $\mc{G}=\mc{E}_{fin}\setminus \mc{B}$ as the set of good configurations. Similarly we define $\mc{G}_n=\mc{E}_n\cap \mc{G}$ and $\mc{B}_n=\mc{E}_{n} \cap \mc{B}$, and similarly for $\mc{G}_{\ge n}$ and $\mc{B}_{\ge n}$. With this notation, we have shown that $\mc{L}(v_\epsilon\circ T)(\zeta)> 0$ only if $\zeta\in \mc{B}$. In particular, to fix this it is natural to add a function supported on $\mc{B}$. Moreover, to use the above proof we also need our function to be non-negative and vanish as $|\zeta|\to \infty$. A natural candidate is the indicator function on $\mc{B}$, which will work when paired with a function of $|\zeta|$ that decreases as $|\zeta|\to \infty$.

The specific function we will use is
\[h_{\epsilon}(\zeta)=v_\epsilon(|\zeta|)+\epsilon \rho_{\epsilon}(\zeta)\]
where 
\[\rho_{\epsilon}(\zeta)=\Delta_\epsilon(|\zeta|) I_{\zeta\in \mc{B}}.\]
We show below in Corollary \ref{cor: lambda_i=1/2: there is a superharmonic function} that this function is superharmonic, at least when one restricts to the set $\mc{E}_{\ge n_0}$, for certain choices of $\epsilon$, which we show exist for small $\kappa\le 0$.

To understand this function, we will need some basic facts about the function $\Delta_\epsilon$, which we collect in the following elementary lemma.

\begin{lemma}
\label{lem: lambda_i=1/2: facts about delta}
If $\kappa+\epsilon>0$, the function $\Delta_\epsilon :\N_0\to (0,1]$ is non-increasing. Moreover, $\lim_{n\to \infty}\Delta_\epsilon(n)=0$ and
\[
\Delta_\epsilon(n)=\l(\frac{n}{n+1+\kappa+\epsilon}\r)\Delta_\epsilon(n-1),\qquad n\ge 1.\label{eqn: lambda_i=1/2: recurrance for the function Delta}
\]
\end{lemma}
\begin{proof}
For the duration of this proof, let $\alpha=\kappa+\epsilon>0$, so that $v_{\epsilon}=u_{\alpha}$ and $\Delta_{\epsilon}(n)=u_{\alpha}(n)-u_{\alpha}(n+1)$. We remind the reader that the basic facts concerning $u_{\alpha}$ are contained in Lemma \ref{lem:lambda_i=1/2:3-term solution}. In particular, we see that
\[\Delta_\epsilon(n)=u_{\alpha}(n)-u_{\alpha}(n+1)=\l(\frac{\alpha}{n+1+\alpha}\r)u_{\alpha}(n)=\l(\frac{\alpha}{n+1+\alpha}\r)\prod_{k=1}^n\frac{k}{k+\alpha}.\]
This makes it clear that $\Delta_\epsilon(n)$ is positive and that $\lim_{n\to \infty}\Delta_\epsilon(n)=0$. Moreover, comparing this formula for $\Delta_{\epsilon}(n)$ and $\Delta_{\epsilon}(n-1)$, we see that
\[\Delta_\epsilon(n)=\l(\frac{\alpha}{n+1+\alpha}\r)\l(\frac{n+\alpha}{\alpha}\r)\l(\frac{n}{n+\alpha}\r)\prod_{k=1}^{n-1}\frac{k}{k+\alpha}=\l(\frac{n}{n+1+\alpha}\r)\Delta_\epsilon(n-1),\]
which is (\ref{eqn: lambda_i=1/2: recurrance for the function Delta}). As $\frac{n}{n+1+\alpha}\le 1$, this proves that $\Delta_\epsilon(n)$ is a non-increasing function of $n$. As $\Delta_\epsilon$ is non-increasing we have that $\Delta_\epsilon(n)\le \Delta_\epsilon(0)=\frac{\alpha}{(1+\alpha)}\le 1$.
\end{proof}

As $0\le \rho_{\epsilon}(\zeta)\le \Delta_{\epsilon}(|\zeta|)$, Lemma \ref{lem: lambda_i=1/2: facts about delta} shows that $\rho_{\epsilon}(\zeta)\in [0,1]$. Moreover, it roughly shows that $\rho_{\epsilon}$ is small when $\zeta$ is large, as $\lim_{n\to \infty}\Delta_\epsilon(n)=0$. However, $\rho_{\epsilon}$ should not be thought of as a non-increasing function, as adding a particle to a configuration $\zeta\in \mc{G}$ may create a configuration in $\mc{B}$, which increases $\rho_{\epsilon}$ from $0$ to $\Delta_\epsilon(|\zeta|+1)>0$.

We give our computation of $\mc{L}(\rho_{\epsilon})(\zeta)$, which is a function of the pair $(|\zeta|,I_{\zeta\in\mc{B}})$, in the following lemma. To help clarify where each term comes from, we will lift the restriction $\lambda_i=1/2$ for this lemma.

\begin{lemma}
\label{lem: lambda_i=1/2:generator on functions of the total and badness}
Fix $\lambda_i,\lambda_e\in [0,\infty)$. For any function $f:\N_0\to \R$, let $\tilde{f}(\zeta)=f(|\zeta|)I_{\zeta\in \mc{B}}$. Then for $\zeta\in \mc{G}_n$ we have that
\[
\mc{L}(\tilde{f})(\zeta)=q_{(+,\mathcal{B})}(\zeta)f(n+1)+q_{(-,\mathcal{B})}(\zeta)f(n-1)
\label{eqn: lambda_i=1/2: Ltildef on Good}
\]
where
\[
q_{(-,\mathcal{B})}(\zeta):=\sum_{x\in \Z}\zeta(x)I_{\zeta^{x-}\in \mc{B}}\;\; \text{ and }\;\;q_{(+,\mathcal{B})}(\zeta):=\sum_{x\in \Z} \zeta(x)\sum_{y=x\pm 1}\lambda(\zeta(y))I_{\zeta^{y+}\in \mc{B}}.
\]
Moreover for $\zeta\in\mc{B}_n$, $n\ge 1$,
\begin{align}
\mc{L}(\tilde{f})(\zeta)=&n(f(n-1)-f(n))+(2\lambda_in+\lambda_b|\zeta|_{\partial})(f(n+1)-f(n))\\
&-q_{(-,\mathcal{G})}(\zeta)f(n-1)-q_{(+,\mathcal{G})}(\zeta)f(n+1),
\label{eqn: lambda_i=1/2: Ltildef on Bad}
\end{align}
where
\[q_{(-,\mathcal{G})}(\zeta):=\sum_{x\in \Z}\zeta(x)I_{\zeta^{x-}\in \mc{G}}\;\; \text{ and }\;\;q_{(+,\mathcal{G})}(\zeta):=\sum_{x\in \Z} \zeta(x)\sum_{y=x\pm 1}\lambda(\zeta(y))I_{\zeta^{y+}\in \mc{G}}\]
In addition, $\mc{L}(\tilde{f})(0)=0$.
\end{lemma}
\begin{proof}
For $\zeta\in \mc{E}_n$, $n\ge 1$, we have that
\begin{align}
\mc{L}(\tilde{f})=&
\sum_{x\in \Z} \zeta(x)\Big(\l(f(n-1)I_{\zeta^{x-}\in \mc{B}}-f(n)I_{\zeta\in\mc{B}}\r)\nonumber\\
&\qquad\qquad+\sum_{y=x\pm 1}\lambda(\zeta(y))\l(f(n+1)I_{\zeta^{y+}\in \mc{B}}-f(n)I_{\zeta\in\mc{B}}\r)\Big)
\end{align}
If $\zeta\in \mc{G}$, $I_{\zeta\in\mc{B}}=0$, and pulling out the remaining factors of $f(n-1)$ and $f(n+1)$ immediately gives (\ref{eqn: lambda_i=1/2: Ltildef on Good}). If instead $\zeta\in \mc{B}$, $I_{\zeta\in\mc{B}}=1$, we expand $I_{\zeta^{x-}\in \mc{B}}=1-I_{\zeta^{x-}\in \mc{G}}$, and similarly for $I_{\zeta^{y+}\in \mc{B}}$, to see that
\begin{align}
    \mc{L}(\tilde{f})(\zeta)=\sum_{x\in \Z} \zeta(x)&\l(\l(f(n-1)-f(n)\r)+\sum_{y=x\pm 1}\lambda(\zeta(y))\l(f(n+1)-f(n)\r)\r)\\&-f(n-1)q_{(-,\mathcal{G})}(\zeta)-f(n+1)q_{(+,\mathcal{G})}(\zeta). \label{eqn: ignore-23482734}
\end{align}
Inserting the expression $\lambda(\zeta(y))=\lambda_i+(\lambda_e-\lambda_i)I_{\zeta(y)=0}$, we see that we may simplify the first sum on the right side of (\ref{eqn: ignore-23482734}) to get
\[\begin{split}&\sum_{x\in \Z}\zeta(x)\l((f(n-1)-f(n))+\sum_{y=x\pm 1}\lambda_i(f(n+1)-f(n))\r)\\
&\qquad+(\lambda_e-\lambda_i)\sum_{x\in \Z}\zeta(x)\sum_{y=x\pm 1}I_{\zeta(y)=0}(f(n+1)-f(n)).\end{split}\]
This is easily simplified to 
$$n(f(n-1)-f(n))+2\lambda_in(f(n+1)-f(n))+(\lambda_e-\lambda_i)|\zeta|_{\partial}(f(n+1)-f(n)),$$ which with (\ref{eqn: ignore-23482734}) proves (\ref{eqn: lambda_i=1/2: Ltildef on Bad}).
\end{proof}

Lemma \ref{lem: lambda_i=1/2:generator on functions of the total and badness} shows that for $\zeta\in \mc{G}_n$
\[
\mc{L}(\rho_{\epsilon})(\zeta)=q_{(+,\mc{B})}(\zeta)\Delta_\epsilon(n+1)+q_{(-,\mc{B})}(\zeta)\Delta_\epsilon(n-1),
\label{eqn: lambda_i=1/2:mcL on rho on good}
\]
while for $\zeta\in \mc{B}_n$,
\begin{align}
\mc{L}(\rho_{\epsilon})(\zeta)=&n(\Delta_{\epsilon}(n-1)-\Delta_{\epsilon}(n))+(n+2\lambda_b)(\Delta_{\epsilon}(n+1)-\Delta_{\epsilon}(n))\\
&-q_{(-,\mathcal{G})}(\zeta)\Delta_{\epsilon}(n-1)-q_{(+,\mathcal{G})}(\zeta)\Delta_{\epsilon}(n+1).
\label{eqn: lambda_i=1/2: mcL on rho on Bad -ver 1}
\end{align}
We will have to carefully simplify some of the terms on the right before proceeding. Denote $\alpha:=\epsilon+\kappa$. Using the recurrence in Lemma \ref{lem: lambda_i=1/2: facts about delta} we see that for $m\in \N$,
\[m(\Delta_{\epsilon}(m-1)-\Delta_{\epsilon}(m))=(1+\alpha)\Delta_\epsilon(m).\label{eqn: ignore-3248374}\]
This gives that
\begin{align}
    &\l(n(\Delta_{\epsilon}(n-1)-\Delta_{\epsilon}(n))+n(\Delta_{\epsilon}(n+1)-\Delta_{\epsilon}(n))\r)\\
    &=(1+\alpha)\Delta_\epsilon(n)-\frac{n}{n+1}(1+\alpha)\Delta_\epsilon(n+1)\\
    &=(1+\alpha)\left(1-\frac{n}{n+1}\frac{n+1}{n+2+\alpha } \right)\Delta_\epsilon(n)\\
    &=(1+\alpha)\left(1-\frac{n}{n+2+\alpha } \right)\Delta_\epsilon(n)=(1+\alpha)\left(\frac{2+\alpha}{n+2+\alpha } \right)\Delta_\epsilon(n).
\end{align}
Finally to deal with the $\lambda_b$-terms in (\ref{eqn: lambda_i=1/2: mcL on rho on Bad -ver 1}) we employ (\ref{eqn: ignore-3248374}) a final time. From this we see that if we define 
\[s_{n}:=(1+\alpha)\left(\frac{2+\alpha}{n+2+\alpha } \right)\;\; \text{ and }\;\;\;t_n:=\frac{2\lambda_b(1+\alpha)}{n+1}\]
then we have the exact expression
\begin{align}
\mc{L}(\rho_{\epsilon})(\zeta)=s_n\Delta_{\epsilon}(n)-t_n\Delta_{\epsilon}(n+1)-q_{(-,\mathcal{G})}(\zeta)\Delta_{\epsilon}(n-1)-q_{(+,\mathcal{G})}(\zeta)\Delta_{\epsilon}(n+1).
\label{eqn: lambda_i=1/2: mcL on rho on Bad -ver 2}
\end{align}

So we see that bounding $\mc{L}(\rho_{\epsilon})(\zeta)$ is reduced to understanding the various $(q_{(\pm ,\mc{B})}(\zeta),\allowbreak q_{(\pm ,\mc{G})}(\zeta))$. Essentially, $q_{(-,\mc{B})}(\zeta)$ is the rate at which the process $\zeta_t$, begun at state $\zeta$, will transition to a new state $\zeta'$ with $\zeta'\in \mc{B}$ by removing a particle. Conversely, $q_{(+,\mc{B})}(\zeta)$ is the rate the process transitions to $\zeta'\in \mc{B}$ by adding a new particle. The same explanation holds for $q_{(\pm ,\mc{G})}(\zeta)$, except that they measure entrance into $\mc{G}$ instead of $\mc{B}$. 

Thus controlling $(q_{(\pm ,\mc{B})}(\zeta),q_{(\pm ,\mc{G})}(\zeta))$ is really a question of understanding ways in which a given configuration can switch from $\mc{B}$ to $\mc{G}$ and vice-versa. We do this in the following result which shows two things. First, there are relatively few ways to go from $\mc{G}$ to $\mc{B}$, so that this transition is a bottleneck for the process. Second, $\mc{B}_{\ge 3}$ is thin, in that from any configuration in $\mc{B}_{\ge 3}$ the process moves to $\mc{G}$ at rate at least one, both through births and through deaths.

\begin{lemma}
\label{lem: lambda_i=1/2: the tight bottleneck on Good}
Assume $\lambda_i=1/2$. For $\zeta\in \mc{G}_{\ge 3}$,
\[
q_{(-,\mc{B})}(\zeta)\le 2\;\;\; \text{ and }\;\;\;
q_{(+,\mc{B})}(\zeta)\le \lambda_e |\zeta|_{\partial}. \label{eqn: ignore-23487238}
\]
For $\zeta\in \mc{B}_{\ge 3}$,
\[
q_{(+,\mc{G})}(\zeta)\ge 1 \;\;\;\text{ and }\;\;\; q_{(-,\mc{G})}(\zeta)\ge 1. \label{eqn: ignore-3428734872}
\]  
\end{lemma}
\begin{proof}
First fix $\zeta\in \mc{G}_{\ge 3}$. For a birth (in $\zeta$) to lead to a bad configuration it must land in an unoccupied site. In particular,
\[q_{(+,\mathcal{B})}(\zeta)=\sum_{x\in \Z} \zeta(x)\sum_{y=x\pm 1}\lambda_e I_{\zeta(y)=0}I_{\zeta^{y+}\in \mc{B}}\le \sum_{x\in \Z} \zeta(x)\sum_{y=x\pm 1}\lambda_e I_{\zeta(y)=0}=\lambda_e|\zeta|_{\partial}.\]
For deaths, note that when a particle dies, the value of $|\zeta|_{\partial}$ can decrease by at most the number of unoccupied neighbors the particle has. In particular, if $|\zeta|_{\partial}\ge 5$, any death will still lead to a good configuration, so $q_{(-,\mc{B})}(\zeta)=0$. Moreover, if $|\zeta|_{\partial}=4$, the only way for a death to lead to a bad configuration is if the particle has two unoccupied neighbors. Call such a particle a singleton, so that $q_{(-,\mc{B})}(\zeta)$ is the number of singletons. As $|\zeta|_{\partial}=4$, there can only be at most two singletons, as each contributes $2$ to $|\zeta|_{\partial}=4$. Thus $q_{(-,\mc{B})}(\zeta)\le 2$. Finally, if $|\zeta|_{\partial}=3$, we note that the support of $\zeta$ must be an interval of the form $\llbracket \ell,r\rrbracket$. Moreover, we must have that $\{\zeta(r),\zeta(\ell)\}=\{1,2\}$, and without loss of generality, we assume that $\zeta(\ell)=2$. However, then only a death at position $\ell$ can lead to a bad configuration (a death at $r$ makes $r$ unoccupied, which gives the particles at $r-1$ a new unoccupied neighbor, so it does not decrease $|\zeta|_{\partial}$), so $q_{(-,\mc{B})}(\zeta)=\zeta(\ell)=2$. Combining these claims gives (\ref{eqn: ignore-23487238}).

Next fix $\zeta\in \mc{B}_{\ge 3}$. Being in $\mc{B}\setminus \{0\}$ implies that the support of $\zeta$ is a single interval, say $\llbracket \ell,r\rrbracket$, with $\zeta(\ell)=\zeta(r)=1$. We also must have $r-\ell\ge 2$, as otherwise the support is $\{\ell,r\}$, which is impossible as $|\zeta|\ge 3>\zeta(\ell)+\zeta(r)=2$. Thus $\ell<\ell+1\le r-1<r$. If $\zeta(\ell+1)\ge 2$, then any death at $\ell$ will lead to a good configuration. Alternatively, if $\zeta(\ell+1)=1$, a death at $\ell+1$ will lead to a good configuration. Thus at least one term in the sum for $q_{(-,\mc{G})}(\zeta)$ is non-zero so $q_{(-,\mc{G})}(\zeta)\ge 1$. Moving on to births, we note that a left birth from $\ell+1$ to $\ell$ will lead to a good configuration, as would a right birth from $r-1$ to $r$. As both of these are births into occupied sites (and thus use $\lambda_i=1/2$), we see that $q_{(+,\mc{G})}(\zeta)\ge \lambda_i\zeta(r-1)+\lambda_i\zeta(\ell+1)\ge 1$. Combining these claims gives (\ref{eqn: ignore-3428734872}).
\end{proof}

Now let $n\ge 3$. Combining Lemma \ref{lem: lambda_i=1/2: the tight bottleneck on Good} with the expressions for $\mc{L}(\rho_{\epsilon})(\zeta)$ in (\ref{eqn: lambda_i=1/2:mcL on rho on good}) and (\ref{eqn: lambda_i=1/2: mcL on rho on Bad -ver 2}), we see that if $\zeta\in \mc{B}_n$
\[\mc{L}(\rho_{\epsilon})(\zeta)\le  s_n\Delta_\epsilon(n)-(1+t_n)\Delta_{\epsilon}(n+1)-\Delta_{\epsilon}(n-1),\label{eqn: lambda_i=1/2:mcL rho on bad - 2}\]
while if $\zeta\in \mc{G}_n$
\[\mc{L}(\rho_{\epsilon})(\zeta)\le \lambda_e|\zeta|_{\partial}\Delta_\epsilon(n+1)+2\Delta_{\epsilon}(n-1). \label{eqn: lambda_i=1/2:mcL rho on good - 2}\]
Now that we have completed our bound on $\mc{L}(\rho_{\epsilon})(\zeta)$, we finally work with $h_{\epsilon}:=v_\epsilon\circ T+\epsilon \rho_{\epsilon}$.

Combining our expressions for $\mc{L}(\rho_{\epsilon})$ with the one for $\mc{L}(v_{\epsilon}\circ T)$ in (\ref{eqn: lambda_i=1/2:mcLv}), for $\zeta\in \mc{G}_n$,
\begin{align}
    \mc{L}(h_{\epsilon})(\zeta)&\le -(\lambda_b(|\zeta|_{\partial}-2) -\epsilon)\Delta_\epsilon(n)+\epsilon \l(\lambda_e|\zeta|_{\partial}\Delta_\epsilon(n+1)+2\Delta_{\epsilon}(n-1)\r)\\
    &=(\epsilon \lambda_e\Delta_\epsilon(n+1)-\lambda_b\Delta_\epsilon(n))|\zeta|_{\partial}+(2\lambda_b+\epsilon)\Delta_\epsilon(n)+2\epsilon \Delta_\epsilon(n-1),
    \label{eqn: lambda_i=1/2:bound on mc of L+rho}
\end{align} 
while for $\zeta\in \mc{B}_{n}$,
\begin{align}
    \mc{L}(h_{\epsilon})(\zeta)\le \epsilon(1+s_n)\Delta_\epsilon(n)-\epsilon(1+t_n)\Delta_{\epsilon}(n+1)-\epsilon\Delta_{\epsilon}(n-1).\label{eqn: lambda_i=1/2:bound on mc of L+rho -2}
\end{align}

We want to show both these terms cannot be positive, which is complicated by the factors of $\Delta_{\epsilon}$ and the coefficients $s_n$ and $t_n$ (which are $o(1))$. However, Lemma \ref{lem: lambda_i=1/2: facts about delta} shows that $\lim_{n\to \infty}\frac{\Delta_\epsilon(n-1)}{\Delta_\epsilon(n)}=1$, which motivates us to restrict to the case where $n$ is large. 

In particular, we see that
\[
\lim_{n\to \infty}\frac{\epsilon(1+s_n)\Delta_\epsilon(n)-\epsilon(1+t_n)\Delta_{\epsilon}(n+1)-\epsilon\Delta_{\epsilon}(n-1)}{\Delta_{\epsilon}(n)}=\epsilon-\epsilon-\epsilon=-\epsilon<0.
\]
Hence there is some large $n_0\in \N$ with $n_0\ge 3$ (so that Lemma \ref{lem: lambda_i=1/2: the tight bottleneck on Good} applies), such that for all $\zeta\in \mc{B}_{\ge n_0}$ we have that
\[\mc{L}(h_{\epsilon})(\zeta)\le -(\epsilon/2)\Delta_{\epsilon}(n)\le 0.\]
For the right hand side of (\ref{eqn: lambda_i=1/2:bound on mc of L+rho}) we must be more careful as there is still the factor of $|\zeta|_{\partial}$. For this, note that if $\epsilon\lambda_e-\lambda_b<0$ then
\[
\lim_{n\to \infty}\frac{\epsilon \lambda_e\Delta_\epsilon(n+1)-\lambda_b\Delta_\epsilon(n)}{\Delta_\epsilon(n)}=\epsilon\lambda_e-\lambda_b<0.
\]
In particular, we may find some larger $n_0$ so that when $n\ge n_0$, the coefficient in front of $|\zeta|_{\partial}$ on the right side of (\ref{eqn: lambda_i=1/2:bound on mc of L+rho}) is negative. In particular, as $|\zeta|_{\partial}\ge 3$, for such $n$ we have that
\begin{align}
\mc{L}(h_{\epsilon})(\zeta)\le (\epsilon \lambda_e\Delta_\epsilon(n+1)-\lambda_b\Delta_\epsilon(n))\cdot 3+(2\lambda_b+\epsilon)\Delta_\epsilon(n)+2\epsilon \Delta_\epsilon(n-1).
\end{align}
Now we note that
\begin{align}
\lim_{n\to \infty}&\frac{(\epsilon \lambda_e\Delta_\epsilon(n+1)-\lambda_b\Delta_\epsilon(n))\cdot 3+(2\lambda_b+\epsilon)\Delta_\epsilon(n)+2\epsilon \Delta_\epsilon(n-1)}{\Delta_{\epsilon}(n)}
\\&=(\epsilon\lambda_e-\lambda_b)\cdot 3+2\lambda_b+3\epsilon=-\lambda_b+3\epsilon (\lambda_e+1).
\end{align}
In particular, as long as we also assume that $-\lambda_b+3\epsilon (\lambda_e+1)<0$, we can find some even larger $n_0\in \N$ such that for all $\zeta\in \mc{G}_{\ge n_0}$ we have
\[\mc{L}(h_{\epsilon})(\zeta)\le 0.\]
Finally, noting $-\lambda_b+3\epsilon (\lambda_e+1)<0$ is equivalent to
\[\epsilon <\frac{\lambda_b}{3(\lambda_e+1)}<\frac{\lambda_b}{\lambda_e},\]
so that the condition $\epsilon\lambda_e-\lambda_b<0$ is redundant.

Altogether, we have shown the following result.

\begin{corollary}
\label{cor: lambda_i=1/2: there is a superharmonic function}
Fix $\lambda_i=1/2$ and $\lambda_e\in (1/2,1]$. Assume $\epsilon>|\kappa|$ is such that 
\[
|\kappa|=2(1-\lambda_e) <\epsilon <\frac{\lambda_b}{3(\lambda_e+1)}.\label{eqn: lambda_i=1/2:epsilon constraint}
\]
Then there is some large $n_0\in \N$ with $n_0\ge 3$, such that for $\zeta\in\mc{E}_{\ge n_0}$,
\[\mc{L}(h_\epsilon)(\zeta)\le 0.\label{eqn: lambda_i=1/2: perturbed superharmonic equation}\]
\end{corollary}

As we have now found our desired superharmonic function, rearranging (\ref{eqn: lambda_i=1/2:epsilon constraint}) and standard martingale theory will now allow us to prove Proposition \ref{proposition: results for lambda_i=1/2: survival for lambda_e<1}.

\begin{proof}[Proof of Proposition \ref{proposition: results for lambda_i=1/2: survival for lambda_e<1}]
An $\epsilon$ solving (\ref{eqn: lambda_i=1/2:epsilon constraint}) exists if and only if
\[2(1-\lambda_e) <\frac{\lambda_b}{3(\lambda_e+1)}=\frac{\lambda_e-1/2}{3(\lambda_e+1)}.\]
For $\lambda_e>0$, this equation is equivalent to 
\[
(13/2)-6\lambda_e^2-\lambda_e <0,
\]
which holds when $\lambda_e>\frac{\sqrt{157}-1}{12}=0.9608...$. As we have assumed that $\lambda_e\ge 0.97$, we see that we may find $\epsilon$ which solves (\ref{eqn: lambda_i=1/2:epsilon constraint}). Fix such an $\epsilon$ and let $n_0\in \N$ be as in Corollary \ref{cor: lambda_i=1/2: there is a superharmonic function}. 

Now as the property of having a non-zero survival probability is independent of the choice of non-zero finite initial configuration, we may choose $M\in \N$ and assume that $|\zeta_0|=M$ without loss of generality. We will choose $M$ later; for now we just assume that $M>n_0$.

We define the stopping time $\tau=\inf \{t:|\zeta_t|\le n_0\}$. Recall the function $h_\epsilon(\zeta)=v_{\epsilon}(|\zeta|)+\epsilon\rho_\epsilon(\zeta)$. By (\ref{eqn: lambda_i=1/2: perturbed superharmonic equation}) this function is superharmonic on the set $\mc{E}_{\ge n_0}$, which contains $\zeta_s$ for all $s<\tau$. As $0\le h_\epsilon(\zeta)\le 1+\epsilon$ and $h_\epsilon$ has bounded increments, the martingale $M^{h_\epsilon}_t$ of Lemma \ref{lem:generator:basic formula for the generator} stopped at the bounded stopping time $t\wedge\tau$ shows that
\[\E[h_{\epsilon}(\zeta_{t\wedge \tau})]\le h_{\epsilon}(\zeta_{0})\]
for any $t>0$. By dropping $\rho_{\epsilon}\ge 0$, we see that
\[\E[h_{\epsilon}(\zeta_{t\wedge \tau})]\ge  \E[v_{\epsilon}(|\zeta_{t\wedge \tau}|)]\ge \E[v_{\epsilon}(|\zeta_\tau|)I_{\tau\le t}]=v_{\epsilon}(n_0)\P(\tau\le t),\]
where we have used that $|\zeta_\tau|=n_0$ on $\{\tau<\infty\}$, as $|\zeta_0|=M>n_0$ and $|\zeta_t|$ only changes by jumps of $\pm 1$.
Moreover, if we denote $M=|\zeta_0|$ we may drop the indicator function in $\rho_{\epsilon}$ to obtain that
\[h_{\epsilon}(\zeta_{0})=v_{\epsilon}(M)+\epsilon \rho_{\epsilon}(\zeta_0)\le v_{\epsilon}(M)+\epsilon \Delta_{\epsilon}(M).\]
Thus by taking the limit $t\to \infty$ we see that
\[v_{\epsilon}(n_0)\P(\tau<\infty)\le v_{\epsilon}(M)+\epsilon \Delta_{\epsilon}(M).\]
We have that $\lim_{M\to \infty}\frac{v_{\epsilon}(M)+\epsilon \Delta_{\epsilon}(M)}{v_{\epsilon}(n_0)}=0$. In particular, we may now choose $M$ large enough that
\[\P(\tau<\infty)\le \frac{v_{\epsilon}(M)+\epsilon\Delta_{\epsilon}(M)}{v_{\epsilon}(n_0)}<1.\]
In particular $\P(\tau=\infty)>0$, and as $\{\tau=\infty\}\subseteq \{\zeta_t\text{ survives}\}$ this completes the proof.
\end{proof}

\section{Results in the case \texorpdfstring{$\lambda_i>1/2$}{lambda\_i>1/2}}
\label{sec:lambda_i>1/2}

Our main tool in this section will be to restrict our process $\zeta_t$ to a finite set, which is a lower bound for $\zeta_t$. On a finite set, as long as the process occupies every point, it evolves identically to a standard branching random walk (i.e. a branching random walk with $\lambda_i=\lambda_e$) with birth rate $\lambda_i$. This will allow us to use existing results on survival and exponential growth for standard branching random walks in the supercritical case from \cite{Rinaldo-BRW-finite-set}.

To do this, we will assume that $\zeta_t$ has been constructed using the standard graphical construction. For a subset $A\subseteq \Z$, let $\zeta_{t,A}$ be the process defined in the same way as $\zeta_t$ with the additional condition that a birth arrow is only allowed to occur if both its source and target lie in $A$.  As removing birth arrows can only decrease the process (see Section \ref{subsec:graphical}), if $\zeta_{0,A}\le \zeta_0$ then $\zeta_{t,A}\le \zeta_t$ for all $t\ge 0$.

Next, we construct a standard branching random walk with birth parameter $\lambda_i$, $\xi_t$, coupled to $\zeta_t$. The process $\xi_t$ responds the same way as $\zeta_t$ to death marks and ignores exterior birth arrows entirely. However, in $\xi_t$, we allow an interior birth arrow with source $(x,n)$ to cause a birth if $\xi_t(x)\ge n$, regardless of whether the target is occupied or empty. Now for a subset $A\subseteq \Z$, we let $\xi_{t,A}$ denote the process restricted to $A$ by suppressing births outside of $A$. It is clear that if $\xi_{0,A}\le \xi_0$ then  $\xi_{t,A}\le \xi_t$ for all $t\ge 0$.

Now, in general there is no relation between $\xi_t$ and $\zeta_t$ or between $\xi_{t,A}$ and $\zeta_{t,A}$. However, if one has $\xi_{0,A}=\zeta_{0,A}$, and if $\xi_{t,A}(x)\ge1$ for all $x\in A$ and $t\le t'$, then we actually have that $\xi_{t,A}=\zeta_{t,A}$ for $t\le t'$. This is because it is easily checked that as long as all the sites in $A$ are occupied for $\xi_{t,A}$, any event in the graphical representation preserves the relation $\xi_{t,A}=\zeta_{t,A}$. In particular if all sites remain occupied forever, then this holds for all $t\ge 0$.

Now to control the behavior of $\xi_{t,A}$, we use the following Theorem 1 from \cite{Rinaldo-BRW-finite-set}. 

\begin{theorem}
    \label{theorem: survival on finite set}
    For any $\lambda_i>1/2$, there is a choice of $n\in \N$, such that for any choice of $\alpha>0$, one may choose $C,c>0$ with the following property: if one starts with an initial condition such that \[\xi_{0,\lbr -n,n \rbr}(x)\ge C \textrm{ for all }x\in \lbr -n,n \rbr,\]
    then with probability at least $1-\alpha$, we have that
    \[\xi_{t,\lbr -n,n \rbr}(x)\ge ce^{(\lambda_i-1/2)t} \text{ for all }x\in \lbr -n,n\rbr \text{ and all }t>0. \label{eqn: finite set process grows for ever}\]
\end{theorem}

Theorem \ref{theorem: survival on finite set} is the one-dimensional case of Theorem 1 of \cite{Rinaldo-BRW-finite-set}, specialized to $\delta=1/2$. In \cite{Rinaldo-BRW-finite-set}, each particle gives birth at total rate $\lambda_1$, split equally between its two neighbors, so their $\lambda_1$ corresponds to our $2\lambda_i$, and $\lambda_1>1$ if and only if $\lambda_i>1/2$. Their branching random walk restricted to $\lbr -n,n\rbr$ suppresses all births whose source or target lies outside $\lbr -n,n\rbr$, so it is our $\xi_{t,\lbr -n,n\rbr}$. In this notation, their Theorem 1 states that if $\lambda_1>1$, there is $n\in \N$ and a positive function $f_n$ on $\lbr -n,n\rbr$ such that for every $\alpha>0$ there is $N=N(\alpha,n)$ with the following property: if $\xi_{0,\lbr -n,n\rbr}(x)>Nf_n(x)$ for all $x\in \lbr -n,n\rbr$, then with probability at least $1-\alpha$, for every $\delta\in(0,1)$,
\[\xi_{t,\lbr -n,n\rbr}(x)>N(1-\delta)f_n(x)e^{(\lambda_1-1)t/2}\text{ for all }x\in \lbr -n,n\rbr \text{ and all }t>0.\]
Here $f_n$ is the Perron-Frobenius eigenvector of the simple random walk killed upon leaving $\lbr -n,n\rbr$, so that $f_n(x)>0$ for every $x\in \lbr -n,n\rbr$. Theorem \ref{theorem: survival on finite set} follows by taking $\delta=1/2$, any $C>N\max_{x\in \lbr -n,n\rbr}f_n(x)$ and $c=\frac{N}{2}\min_{x\in \lbr -n,n\rbr}f_n(x)>0$, and noting that $(\lambda_1-1)/2=\lambda_i-1/2$.

\subsection{Process survives with positive probability}

\begin{theorem}
    Assume that $\la_i>1/2$ and $\la_e>0$. There exists a constant $c>0$ such that for any time $t_0>0$ and any bounded interval $I$ of $\Z$, $\zeta_t(x)\geq ce^{(\la_i-1/2)(t-t_0)}$ for all $x\in I$ and all $t>t_0$ with positive probability. 
\end{theorem}
\begin{proof}

Assume that the hybrid process $(\zeta_t)$ starts with finitely many  particles at time $t=0$. Let $n$ be as in Theorem \ref{theorem: survival on finite set}. Then, there exists an integer $k$ such that
$I\subset \bigcup_{j=-k}^kB_j,$
where $B_j=\lbr j(2n+1)-n,j(2n+1)+n\rbr$ for $j=-k,\dots,k$ are the translates of $\lbr -n,n\rbr$.
Given that $\la_i>0$ and $\la_e>0$, for any $C>0$ and any time $t_0>0$ there is a positive probability that at time $t_0>0$, $\zeta_{t_0}(x)\geq C$ for all $x$ in $\bigcup_{j=-k}^k B_j$.  Moreover, by using the graphical construction we can couple the hybrid process with the union of restricted branching random walks on $B_j$ for $j=-k,\dots,k$, started at time $t_0$ with the initial condition $\xi_{t_0,B_j}(x)=C$ for all $x\in B_j$, so that $\zeta_t$ dominates this union for all $t>t_0$, as long as the restricted branching random walks leave no site of $\bigcup_j B_j$ empty. This is so because then the hybrid process restricted to each $B_j$ (the process $\zeta_{t,B_j}$ defined above, started at time $t_0$ with the same initial condition) has the same dynamics as a branching random walk with birth rate $\la_i$ inside $B_j$. Hence, to prove the result it is enough to show it for the union of restricted branching random walks on $B_j$ for $j=-k,\dots,k$. This is our next step.

By Theorem \ref{theorem: survival on finite set}, there exist two constants $C>0$ and $c>0$ such that if $\xi_{0,B}(y)\ge C$ for all $y$ in $B=\lbr -n,n\rbr$ then $\xi_{t,B}(y)\geq ce^{(\la_i-1/2)t}$ for all $y$ in $B$ and all $t>0$ with positive probability. Hence, by translation invariance, we have for every $j=-k,\dots,k$ that the restricted branching random walk on $B_j$ started at time $t_0$ with this initial condition has the following property with positive probability. For all times $t>t_0$, $\xi_{t,B_j}(y)\geq ce^{(\la_i-1/2)(t-t_0)}$ for all $y$ in $B_j$. Since these events, and the event at time $t_0$, depend on the graphical construction in the disjoint regions $B_j\times (t_0,\infty)$ and $\Z\times [0,t_0]$, they are independent and their (finite) intersection has positive probability. 

\end{proof}

\bigskip

DATA AVAILABILITY

We do not generate or analyze any datasets. This is a mathematical work.

\bigskip

CONFLICTS OF INTEREST

The authors declare that there are no known conflicts of interest associated with this work.

\bibliographystyle{abbrv}
\bibliography{main}

\end{document}